\documentclass[a4paper,12pt]{amsart}
\usepackage[utf8]{inputenc}
\usepackage[T1]{fontenc}
\usepackage[english]{babel}
\usepackage{amsmath, amssymb, amsthm}
\usepackage{geometry}
\usepackage{graphicx}
\usepackage{float}
\usepackage{listings}
\usepackage{xcolor}
\usepackage{url}
\usepackage{xcolor}

\usepackage{url}
\usepackage{hyperref}
\hypersetup{
    colorlinks=true,
    linkcolor=blue,
    citecolor=blue,
    urlcolor=blue
}

\usepackage{longtable}
\newtheorem{theorem}{Theorem}[section]
\newtheorem{lemma}[theorem]{Lemma}
\newtheorem{proposition}[theorem]{Proposition}
\newtheorem{conjecture}[theorem]{Conjecture}
\newtheorem{remark}[theorem]{Remark}
\theoremstyle{definition}

\title[Perfect powers in the Perrin and Padovan sequences]{\textbf{Perfect powers with bases up to \(10^4\) in the Perrin and Padovan sequences }}

\author[Y. Bagayoko]{Youba Bagayoko}
\address{Y. Bagayoko, UFR SAT, Universit\'e Alioune Diop, Bambey, 30, S\'en\'egal}
\email{youba.bagayoko@uadb.edu.sn}

\author[C. Deme]{Cherif B. Deme}
\address{C. Deme, UFR SAT, Universit\'e Alioune Diop, Bambey, 30, S\'en\'egal}
\email{cherifbachir.deme@uadb.edu.sn}

\author[B. Faye]{Bernadette Faye}
\address{B. Faye,
	UFR SAT, Universit\'e Alioune Diop, Bambey, 30, S\'en\'egal}
\email{bernadette.faye@uadb.edu.sn}

\begin{document}

\maketitle
\begin{abstract}
Let \((P_n)_{n \geq 0}\) be the sequence of Padovan numbers and \((R_n)_{n \geq 0}\) the sequence of Perrin numbers. In this article, we solve the Diophantine equation \(U_n = y^k\), where \(U_n \in \{P_n, R_n\}\), \(k \geq 2\) and \(2 \leq y \leq 10^4\). We show that there are no solutions for the Perrin sequence, and the only solutions for the Padovan sequence are \(4, 9, 16\), and \(49\).
\end{abstract}

\noindent\textbf{Keywords:}
Perrin sequence, Padovan sequence, perfect powers,
Diophantine equation, linear forms in logarithms, continued fractions.
\section{Introduction}

Let \((P_n)_{n\geq 0}\) be the sequence of Padovan numbers, and \((R_n)_{n\geq 0}\) the sequence of Perrin numbers. These two sequences are linear recurrences of order 3 defined by: 
\[
P_0=P_1=P_2=1, \quad P_n = P_{n-2} + P_{n-3} \quad(n\geq 3),
\]
\[
R_0=3, \quad R_1=0, \quad R_2=2, \quad R_n = R_{n-2}+R_{n-3} \quad (n \geq 3).
\]

They are the OEIS sequences A001608 and A000931 \cite{oeisperrin, oeispadovan}, with the shift \(P_n = \text{A000931}(n+5)\). They share the same characteristic polynomial \(x^3-x-1\), whose roots are \(\alpha = 1.3247\cdots \) (the plastic number, the dominant real root), and \(\beta, \gamma\) complex conjugates of modulus \(|\beta| = |\gamma| = \alpha^{-1/2} < 1\). The search for perfect powers in linear recurrences is a classical problem. For the Fibonacci and Lucas sequences, it was completely solved by Bugeaud, Mignotte and Siksek \cite{bugeaud2006classical}. For the Perrin and Padovan sequences, Pethő \cite{petho2001} and Bugeaud and Kaneko \cite{bugeaud2019perfect} proved that the number of solutions is finite, but their method (based on the subspace theorem) does not allow one to compute them. Recently, Güney Duman \cite{guney2024} solved the equations \(R_n - R_m = x^a\), \(P_n - P_m = x^a\), and \(R_n = x^a\) for bases \(2 \le x \le 10\) and \(a \ge 1\) using a reduction based on continued fractions. This article builds on this work and extends the classification to a larger set of bases.

\vspace{0.3cm}
The paper is organized as follows. In Section 2, we recall some preliminary results. In Section 3, we study the Perrin sequence, and in Section 4, we treat the Padovan sequence. The Appendix contains the SageMath code used for the computations.

\begin{theorem}\label{theormePrincipal}
Let \(y,k\) be integers such that \(2\leq y \leq 10^4\) and \(k\geq 2\). Then
\begin{enumerate}
    \item [(a)] for all \(n\geq 0\), we have \(R_n \neq y^k\);
    \item[(b)] the solutions \((n,y,k)\) of \(P_n = y^k\) are exactly \((6,2,2)\), \((9,3,2)\), \((11,2,4)\), \((11,4,2)\) and  \((15,7,2)\).
\end{enumerate}
\end{theorem}
\section{Preliminaries}
\subsection{Binet’s formula}\label{binet}
Let \(\alpha > 1\) be the real root of \(x^3-x-1\) and \(\beta, \gamma\) the complex roots. Since \(\alpha\beta\gamma=1\) and \(\beta\gamma=|\beta|^2\), we obtain \(|\beta|=|\gamma|=\alpha^{-1/2}\). Moreover,
\[
R_n = \alpha^n + \beta^n+ \gamma^n, \quad P_n= a\alpha^n + b\beta^n+c\gamma^n
\]
where \(a = \frac{\alpha^2 + \alpha} {3\alpha^2 - 1} = 0.72212 \cdots\), \(b= \frac{\beta^2+\beta}{3\beta^2-1}\), \(c = \bar{b}\) and \(|b| = |c| = 0.24537\cdots .\) These Binet formulas are justified by checking the initial values and the recurrence relation. The number \(a\) is a root of \(23x^3-23x^2+6x-1\). By the rational root theorem, any rational root
of this polynomial must belong to
\[
\left\{-1,1,-\frac{1}{23},\frac{1}{23}\right\}.
\]
A direct computation shows that none of these candidates is a root.
Hence \(a\notin\mathbb{Q}\). Since \(a \in \mathbb{Q}(\alpha)\) and \([\mathbb{Q}(\alpha):\mathbb{Q}]=3\) is prime, the degree of \(a\) must be \(1\) or \(3\). Because \(a \notin \mathbb{Q}\), its degree is \(3\), which means the polynomial is irreducible (its conjugates \(a, b, c\) are distinct).

\begin{lemma}\label{lem:erreur_binet}
    For all \(n \geq 0\), 
\[|R_n-\alpha^n|\leq 2\alpha^{-n/2}, \quad |P_n - a\alpha^n|\leq 2|b|\alpha^{-n/2} < \frac{1}{2}\alpha^{-n/2}.\]
\end{lemma}

\begin{proof} 
We have 
\[R_n - \alpha^n=\beta^n+\gamma^n \quad \text{and} \quad P_n-a\alpha^n=b\beta^n +c\gamma^n.\]
From Section \ref{binet}, we know that \(|\beta|=|\gamma|=\alpha^{-1/2}\). Moreover, \(c=\bar{b}\), thus \(|b| = |c|\). By the triangle inequality,
\[|R_n-\alpha^n|\leq |\beta|^n + |\gamma|^n=2\alpha^{-n/2}\]
and
\[|P_n-a\alpha^n|\leq |b||\beta|^n + |c||\gamma|^n = 2|b|\alpha^{-n/2}\]
As \(2|b|=0.4907\cdots <\frac{1}{2}\), we obtain
\[|P_n-a\alpha^n| < \frac{1}{2}\alpha^{-n/2}.\]
\end{proof}
\begin{lemma}\label{lem:croissance}
   For all \(n\geq 1\), \(R_n < \alpha^{n+1}\) and \(P_n<\alpha^n\). Hence, if \(U_n = y^k\) where \(U_n \in \{P_n, R_n\}\), with \(n \geq 1\), \(y \geq 2\) and \(k \geq 2\), then \(k < n\).
\end{lemma}

\begin{proof}
We proceed by strong induction on \(n\). Since \(\alpha^3 = \alpha + 1\), we also have \(\alpha^4 = \alpha^2 + \alpha\).

\textbf{Base case:} For \(n=1\), we have \(R_1 = 0 < \alpha^2\) and \(P_1 = 1 < \alpha\). For \(n=2\), \(R_2 = 2 < \alpha^3\) and \(P_2 = 1 < \alpha^2\). For \(n=3\), \(R_3 = 3 < \alpha^4\) and \(P_3 = 2 < \alpha^3\). For \(n=4\), \(R_4 = 2 < \alpha^5\) and \(P_4 = 2 < \alpha^4\).

\textbf{Inductive step:} Let \(n\geq 5\). Suppose the inequalities hold for all integers \(m\) such that \(1 \le m < n\). In particular, they are true for \(n-2\) and \(n-3\) (which are \(\geq 2\)).

For the Perrin sequence:
\[
R_n = R_{n-2} + R_{n-3} < \alpha^{n-1} + \alpha^{n-2} = \alpha^{n-3}(\alpha^2 + \alpha) = \alpha^{n-3}\cdot\alpha^4 = \alpha^{n+1}.
\]

For the Padovan sequence:
\[
P_n = P_{n-2} + P_{n-3} < \alpha^{n-2} + \alpha^{n-3} = \alpha^{n-3}(\alpha + 1) = \alpha^{n-3}\cdot\alpha^3 = \alpha^n.
\]

Hence both inequalities hold for all \(n \geq 1\).

\textbf{Proof of \(k< n\):} We first show that \(\alpha^{n+1} < 2^n\) for all \(n \geq 1\). This inequality is equivalent to 
\[
\alpha < \left(\frac{2}{\alpha}\right)^n .
\]
For \(n=1\), it reads \(\alpha < 2/\alpha\), that is \(\alpha^2 < 2\), which holds since \(\alpha^2 < 1.76\). As \(2/\alpha > 1\), the sequence \(\left(2/\alpha\right)^n\) is strictly increasing, so the inequality holds for all \(n \geq 1\).

Since \(y \geq 2\), we have \(y^k \geq 2^k\). Moreover, \(P_n < \alpha^n < \alpha^{n+1}\). We therefore obtain, in both cases, the chain
\[
2^k \leq y^k = U_n < \alpha^{n+1} < 2^n .
\]
Thus \(2^k < 2^n\), hence \(k < n\).
\end{proof}

\begin{lemma}\label{lem:non_nul}
If \(n \geq 1\), then \(\alpha^n \notin \mathbb{Q}\) and \(a\alpha^n \notin \mathbb{Q}\). 
In particular, \(y^k\alpha^{-n} \neq 1\) and \(y^ka^{-1}\alpha^{-n} \neq 1\) for all integers \(y \geq 2\) and \(k \geq 1\). 
We deduce that the numbers \(\Lambda_R = y^k\alpha^{-n} - 1\) and \(\Lambda_P = y^ka^{-1}\alpha^{-n} - 1\) are nonzero.
\end{lemma}

Before proving this lemma, let us recall a classical result of field theory. Since the polynomial \(f(x) = x^3 - x - 1\) is irreducible over \(\mathbb{Q}\), its roots \(\alpha, \beta, \gamma\) are conjugates. By the isomorphism extension theorem \cite{lang2002algebra}, there exists a unique \(\mathbb{Q}\)-automorphism of the splitting field \(\mathbb{K} = \mathbb{Q}(\alpha, \beta, \gamma)\) such that:
\[
\sigma: \mathbb{K} \longrightarrow \mathbb{K}, \quad \text{with } \sigma(\alpha)=\beta, \quad \sigma(\beta)=\gamma, \quad \sigma(\gamma)=\alpha.
\]

\begin{proof} 
Suppose, for contradiction, that \(\alpha^n \in \mathbb{Q}\). Let us write \(\alpha^n = r \in \mathbb{Q}\). 
Applying the homomorphism \(\sigma\) to this equality, we obtain \(\sigma(\alpha^n) = \sigma(r)\).
Since \(\sigma\) is a field homomorphism, \(\sigma(\alpha^n) = (\sigma(\alpha))^n = \beta^n\). 
On the other hand, as \(r \in \mathbb{Q}\), it is fixed by \(\sigma\), thus \(\sigma(r) = r\).
Therefore, we get:
\[ \beta^n = r. \]
Since by hypothesis \(\alpha^n = r\), we get:
\[ \beta^n = \alpha^n. \]
Taking moduli, we get \(|\beta|^n = |\alpha|^n\). 
However, we know that \(|\beta| = \alpha^{-1/2} < 1\) and \(\alpha > 1\). 
Thus, for \(n \geq 1\), we have \(|\beta|^n < 1 < \alpha^n\), which contradicts the equality \(|\beta|^n = \alpha^n\).

Similarly, suppose for contradiction that \(a\alpha^n = r \in \mathbb{Q}\). Applying \(\sigma\) yields \(b\beta^n = r\), because \(\sigma(\alpha) = \beta\) and \(\sigma(a) = b\) (indeed, \(a\) is a polynomial in \(\alpha\)). Therefore, we get \(|b||\beta|^n = a\alpha^n\). This is impossible because \(|b||\beta|^n < 1/4 < a\alpha^n\) (since \(a\alpha > 0.95\)).
\end{proof}
\subsection{Heights and Matveev's Theorem}

For an algebraic number  \(\theta\) of degree \(d\), with minimal polynomial \(a_0 \prod_{i=1}^d (X - \theta_i) \in \mathbb{Z}[X]\), the   logarithmic Weil height is defined by:
\[
h(\theta) = \frac{1}{d} \left( \log |a_0| + \sum_{i=1}^d \log \max\{1, |\theta_i|\} \right).
\]
In our context (where \(y\) is an integer such that \(2 \le y \le 10^4\)), we use the  following heights:
\begin{itemize}
    \item[•]  \(h(y) = \log y\) since \(y\) is an integer.
    \item[•]  \(h(\alpha) = \frac{1}{3} \log \alpha\): the minimal polynomial of \(\alpha\) is \(x^3 - x - 1\) (thus \(a_0=1\)). As \(|\beta| = |\gamma| < 1\), its Mahler measure  is \(\alpha\).
    \item[•]  \(h(a) = h(a^{-1}) = \frac{1}{3} \log 23\): the minimal polynomial of \(a\) is \(23x^3 - 23x^2 + 6x - 1\) (thus \(a_0=23\)). As \(a < 1\) and \(|b| = |c| < 1\), its Mahler measure  is \(23\).
\end{itemize}

We recall Matveev’s theorem in the explicit form given in \cite[Theorem 9.4]{bugeaud2006classical}.
\begin{theorem}[Matveev \cite{matveev2000}]\label{thm:matveev}
Let \(K\) be a number field of degree \(D\). Let \(\gamma_1, \dots, \gamma_t \in K\) be positive real numbers, \(b_1, \dots, b_t \in \mathbb{Z}\), and 
\[ \Lambda = \gamma_1^{b_1} \cdots \gamma_t^{b_t} - 1 \neq 0. \]
Let \(B \ge \max |b_i|\) and \(A_i \ge \max\{D \, h(\gamma_i), |\log \gamma_i|, 0{.}16\}\) for \(i = 1, \dots, t\). Then:
\[
\log |\Lambda| > -1{.}4 \cdot 30^{t+3} \, t^{4{.}5} \, D^2 (1 + \log D)(1 + \log B) A_1 \cdots A_t.
\]
\end{theorem}
We apply this theorem with the  field  \(K = \mathbb{Q}(\alpha) \subset \mathbb{R}\), of degree  \(D = 3\).

\subsection{Continued fractions}

Let \(\tau\) be an irrational number with convergents \(p_j/q_j\) (\(q_0 = 1\)) and let \(\|x\|\) be the distance from \(x\) to the nearest integer. Recall that \(|q_j \tau - p_j| < 1/q_{j+1}\) and, for \(j \geq 1\), \(\|q_j \tau\| = |q_j \tau - p_j|\).

\begin{lemma}[Best approximation,\ homogeneous case]\label{lem:meilleure_approx}
Let \(K \geq 1\). If \(0 < n < q_K\) and \(k \in \mathbb{Z}\), then
\[
|n\tau - k| \geq |q_{K-1}\tau - p_{K-1}| > \frac{1}{q_K + q_{K-1}} > \frac{1}{2q_K}.
\]
\end{lemma}
\begin{proof}
The first inequality is Lagrange's best approximation property for convergents,  and the second is the lower bound for \(|q_{K-1}\tau - p_{K-1}|\); see \cite[Chap. X]{hardy2008introduction}.
\end{proof}

\begin{lemma}[Inhomogeneous case, Dujella–Pethő type]\label{lem:dujella}
Let \(\tau\) be an irrational number, \(\mu \in \mathbb{R}\), \(M \geq 1\) a real number, \(p/q\) a convergent of  \(\tau\) with \(q = q_j, \ j \geq 1\), and set
\[
\varepsilon := \|\mu q\| - M \|\tau q\|.
\]
If \(\varepsilon > 0\) and the integers \(n, k\) satisfy \(1 \leq n \leq M\) and \(|n\tau - k + \mu| < \delta\), then \(\delta > \varepsilon/q\).
\end{lemma}
\begin{proof}
We have
\[
q(n\tau - k + \mu) = n(q\tau - p) + (np - kq) + q\mu.
\]
Since \(np - kq\) is an integer, taking the distance to the nearest integer yields
\[
q|n\tau - k + \mu| \ge \|n(q\tau - p) + q\mu\| \ge \|q\mu\| - n\|q\tau\|.
\]
Using the assumption \(n \le M\), we get
\[
q|n\tau - k + \mu| \ge \|q\mu\| - M\|q\tau\| = \varepsilon.
\]
Therefore, if \(|n\tau - k + \mu| < \delta\), it follows that \(\delta > \varepsilon/q\).
\end{proof}

\begin{remark}
Lemma \ref{lem:dujella} is the lemma of Dujella--Pethő \cite{dujella1998generalization}, in the form of \cite{bravo2016miskolc}, with a short proof. It requires \(\varepsilon > 0\). In the homogeneous case \(\mu = 0\), we have  \(\|\mu q\| = 0\) and \(\varepsilon < 0\), so the lemma does not apply; this is why Lemma \ref{lem:meilleure_approx} is used for the Perrin sequence.
\end{remark}

\section{The Perrin sequence}
\label{sec:perrin}

Throughout this section, we assume  \(y \geq 2\), \(k \geq 2\) and \(R_n = y^k\). As \(R_0 = 3\), \(R_1 = 0\), \(R_2 = 2\) and \(R_3 = 3\) are not of this form, we have \(n \geq 4\).

\subsection{A bound via Matveev’s theorem}

\begin{proposition}\label{prop:borne_perrin}
If \(R_n = y^k\) with \(n \geq 4\), \(y \geq 2\), \(k \geq 2\), then \(k < n\) and
\begin{equation}\label{eq:borne_perrin}
\frac{3}{2} n \log \alpha < \log 2 + 1{.}2266 \cdot 10^{10} (\log y) (1 + \log n).
\end{equation}
\end{proposition}

\begin{proof}
The inequality \(k < n\) follows from Lemma \ref{lem:croissance}. Set \(\Lambda_R = y^k \alpha^{-n} - 1\). By Binet’s formula and Lemma \ref{lem:erreur_binet}, we have:
\[
|\Lambda_R| = \frac{|R_n - \alpha^n|}{\alpha^n} \leq 2\alpha^{-3n/2}.
\]
Moreover, \(\Lambda_R \neq 0\) by Lemma \ref{lem:non_nul}. 
We apply Theorem \ref{thm:matveev} with \(t = 2\), \(D = 3\), \(\gamma_1 = y\), \(\gamma_2 = \alpha\), \(b_1 = k\), \(b_2 = -n\), and \(B = n\) (since \(k < n\)). We have:
\[
A_1 = 3 \log y, \quad A_2 = \log \alpha \leq 0{.}2812.
\]
The Matveev constant is:
\[
C_P = 1{.}4 \cdot 30^5 \cdot 2^{4{.}5} \cdot 3^2 (1 + \log 3) \cdot 3 \log \alpha < 1{.}2266 \cdot 10^{10}.
\]
We therefore obtain:
\[
\log |\Lambda_R| > -1{.}2266 \cdot 10^{10} (\log y)(1 + \log n).
\]
Combining this with the upper bound \(\log |\Lambda_R| \leq \log 2 - \frac{3}{2}n \log \alpha\), we obtain:
\[
\frac{3}{2} n \log \alpha - \log 2 < 1{.}2266 \cdot 10^{10} (\log y)(1 + \log n).\quad \text{This is } \ (\ref{eq:borne_perrin}).
\]
\end{proof}
\textbf{Global upper bound for \(y \le 10^4\).}
Since \(y \le 10^4\), we have \(\log y \le \log(10^4) < 9{.}2104\). We bound the constant:
\[
1{.}2266 \cdot 10^{10} \log y \leq 1{.}2266 \cdot 10^{10} \times 9{.}2104 < 1{.}13 \cdot 10^{11}.
\]
Inequality \eqref{eq:borne_perrin} therefore becomes  uniform for all bases \(2 \le y \le 10^4\):
\[
\frac{3}{2} n \log \alpha - \log 2 < 1{.}13 \cdot 10^{11} (1 + \log n).
\]
Dividing by \(\frac{3}{2} \log \alpha > 0.4217\), we obtain:
\[ n < 2 + 2.679 \cdot 10^{11} (1 + \log n). \]
For \(n \geq 4\), we have \(1 + \log n \leq 2 \log n\) and \(2 \leq 2 \log n\). Hence,
\[ n < 2 \log n + 2.679 \cdot 10^{11} (2 \log n) < 5.36 \cdot 10^{11} \log n. \]
Therefore, we get:
\[ \frac{n}{\log n} < 5.36 \cdot 10^{11}. \]
To obtain an explicit bound on \(n\), we use the following analytic lemma, due to Guzmán Sánchez and Luca \cite[Lemma 7]{guzman2014}.

\begin{lemma}[Guzmán Sánchez -- Luca]\label{lem:analytique}
Let \(m \geq 1\), \(T > (4m^2)^m\) and \(x > 0\) be  real numbers. If \ \(\frac{x}{(\log x)^m} < T\), then \(x < 2^m T (\log T)^m\).
\end{lemma}

Let us apply this lemma with \(m=1\), \(x=n\) and \(T = 5{.}36 \cdot 10^{11}\). 
We have \(T > 4\) and  \(\frac{n}{\log n} < T\). This lemma then gives:
\[
n < 2 \cdot T \log T.
\]
Since \( \log T < 27.01 \), we obtain:
\[
n < 2 \times (5.36 \cdot 10^{11}) \times 27.01 \le 2.90 \cdot 10^{13}.
\]
Hence, for every base  \(2 \le y \le 10^4\), every solution satisfies:
\[
n \leq N_0 = 2.90 \cdot 10^{13}.
\]
\subsection{Reduction of the bound (homogeneous case)}
\begin{proposition}\label{prop:reduc_perrin}
Let $R_n = y^k$ with $n \geq 4$, $k \geq 2$, and set $\tau = \log \alpha / \log y$. Then $\tau$ is irrational and
\[
|n\tau - k| < \frac{4}{\log y} \alpha^{-3n/2}.
\]
If $n < q_K$ for some $K \geq 1$, where $q_K$ is the denominator of the \(K\)-th convergent of $\tau$, then
\begin{equation}
n < \frac{2}{3 \log \alpha} \log \frac{8 q_K}{\log y}.
\label{eq:borne_n_dujella}
\end{equation}
\end{proposition}
\begin{proof}
First, let us prove that \(\tau\) is irrational. Suppose for contradiction that \(\tau = r/s \in \mathbb{Q}\) with \(r,s \ge 1\). Then \(\alpha^s = y^r \in \mathbb{Q}\), which contradicts Lemma \ref{lem:non_nul}. Thus, \(\tau\) is irrational.

By Lemma \ref{lem:erreur_binet}, we have
\[
|R_n - \alpha^n| \le 2\alpha^{-n/2}.
\]
Dividing by \(\alpha^n\), we get
\[
\left| \frac{y^k}{\alpha^n} - 1 \right| \le 2\alpha^{-3n/2}.
\]
Set \(\Lambda = k \log y - n \log \alpha\). Then \(e^\Lambda = \frac{y^k}{\alpha^n}\) (and \(e^{-\Lambda} = \frac{\alpha^n}{y^k}\)). Hence,
\[
|e^\Lambda - 1| \le 2\alpha^{-3n/2}.
\]
For \(n \ge 4\), this quantity is strictly less than \(1/2\). Setting \(u = e^\Lambda - 1\), we have \(e^\Lambda = 1+u\) and \(|u| \le 2\alpha^{-3n/2} < \frac{1}{2}\). Consequently, \(\Lambda = \log(1+u)\). Using the inequality \(|\log(1+u)| \le 2|u|\) (for \(|u| \le \frac{1}{2}\)), we obtain:
\[
|\Lambda| = |\log(1+u)| \le 2|u| \le 4\alpha^{-3n/2}.
\]
On the other hand, since \(\tau = \frac{\log \alpha}{\log y}\), we can write:
\[
\Lambda = k \log y - n \log \alpha = -(n \log \alpha - k \log y) = -(n\tau - k) \log y.
\]
Since \(y \ge 2\), we have \(\log y > 0\). Thus, \(|\Lambda| = |n\tau - k| \log y\). Dividing by \(\log y\), we get:
\begin{equation}\label{eq:approx_frac}
|n\tau - k| \le \frac{4\alpha^{-3n/2}}{\log y}.
\end{equation}
\end{proof}
\medskip
\textbf{Application of the Best Approximation Lemma.} Let us fix a base \(2 \le y \le 10^4\). We consider the continued fraction expansion of \(\tau = \frac{\log \alpha}{\log y} = [a_0; a_1, a_2, \dots]\) and its convergents \(p_j/q_j\). Since \(\tau\) is irrational, it has infinitely many convergents. Let us choose \(K \ge 1\) such that \(q_K > N_0 = 2.90 \times 10^{13}\). For every solution, we have \(0 < n \le N_0 < q_K\). Lemma \ref{lem:meilleure_approx} then gives:
\begin{equation}\label{eq:minoration}
|n\tau - k| > \frac{1}{2q_K}.
\end{equation}
Combining \eqref{eq:approx_frac} and \eqref{eq:minoration}, we obtain:
\[
\frac{1}{2q_K} < \frac{4\alpha^{-3n/2}}{\log y}.
\]
Hence \(\alpha^{3n/2} < \frac{8q_K}{\log y}\). Taking  logarithms, we get:
\[
\frac{3}{2}n \log \alpha < \log \left( \frac{8q_K}{\log y} \right).
\]
Consequently,
\begin{equation}\label{eq:nouvelle_borne}
n < \frac{2}{3\log \alpha} \log \left( \frac{8q_K}{\log y} \right).
\end{equation}

\textbf{Iteration.} Let us fix \(y\). We set \(M_0 = N_0 = 2.90 \cdot 10^{13}\) (so \(n \le M_0\)). For \(j \ge 0\), let \(K_j\) be the smallest index \(K \ge 1\) such that \(q_K > M_j\), and
\[
M_{j+1} = \frac{2}{3 \log \alpha} \log \frac{8 q_{K_j}}{\log y}.
\]
As \(n \le M_j < q_{K_j}\), Proposition \ref{prop:reduc_perrin} gives \(n < M_{j+1}\). We stop when \(M_{j+1} \ge M_j\).

Applying this algorithm to each base \(2 \le y \le 10^4\) (program in Appendix \ref{app:code}), we observe that the bound stabilizes after a few iterations. The largest final bound is \(\max_y M_{\mathrm{final}}(y) = 43.596\), attained for \(y = 3480\), \(R_{29} = 3480\), which corresponds to a solution with \(k=1\); this is exactly why the reduction stops at this maximum value for this base. Thus every solution with \(k \ge 2\) satisfies \(n \le 43\).

It remains to examine the terms \(R_n\) with \(4 \le n \le 43\). An integer \(N \ge 2\) is of the form \(y^k\) with \(y \ge 2\) and \(k \ge 2\) if and only if the gcd of the exponents in its prime factorization is at least 2.\\ Table 1 gives these terms, their factorization, and this gcd.

\begin{table}[htbp]
\centering
\footnotesize
\renewcommand{\arraystretch}{1.1} 
\begin{tabular}{rrlc|rrlc}
\hline
\(n\) & \(R_n\) & Factorization & gcd & \(n\) & \(R_n\) & Factorization & gcd \\
\hline
4 & 2 & \(2\) & 1 & 24 & 853 & \(853\) & 1 \\
5 & 5 & \(5\) & 1 & 25 & 1130 & \(2 \cdot 5 \cdot 113\) & 1 \\
6 & 5 & \(5\) & 1 & 26 & 1497 & \(3 \cdot 499\) & 1 \\
7 & 7 & \(7\) & 1 & 27 & 1983 & \(3 \cdot 661\) & 1 \\
8 & 10 & \(2 \cdot 5\) & 1 & 28 & 2627 & \(37 \cdot 71\) & 1 \\
9 & 12 & \(2^{2} \cdot 3\) & 1 & 29 & 3480 & \(2^{3} \cdot 3 \cdot 5 \cdot 29\) & 1 \\
10 & 17 & \(17\) & 1 & 30 & 4610 & \(2 \cdot 5 \cdot 461\) & 1 \\
11 & 22 & \(2 \cdot 11\) & 1 & 31 & 6107 & \(31 \cdot 197\) & 1 \\
12 & 29 & \(29\) & 1 & 32 & 8090 & \(2 \cdot 5 \cdot 809\) & 1 \\
13 & 39 & \(3 \cdot 13\) & 1 & 33 & 10717 & \(7 \cdot 1531\) & 1 \\
14 & 51 & \(3 \cdot 17\) & 1 & 34 & 14197 & \(14197\) & 1 \\
15 & 68 & \(2^{2} \cdot 17\) & 1 & 35 & 18807 & \(3 \cdot 6269\) & 1 \\
16 & 90 & \(2 \cdot 3^{2} \cdot 5\) & 1 & 36 & 24914 & \(2 \cdot 12457\) & 1 \\
17 & 119 & \(7 \cdot 17\) & 1 & 37 & 33004 & \(2^{2} \cdot 37 \cdot 223\) & 1 \\
18 & 158 & \(2 \cdot 79\) & 1 & 38 & 43721 & \(43721\) & 1 \\
19 & 209 & \(11 \cdot 19\) & 1 & 39 & 57918 & \(2 \cdot 3 \cdot 7^{2} \cdot 197\) & 1 \\
20 & 277 & \(277\) & 1 & 40 & 76725 & \(3^{2} \cdot 5^{2} \cdot 11 \cdot 31\) & 1 \\
21 & 367 & \(367\) & 1 & 41 & 101639 & \(37 \cdot 41 \cdot 67\) & 1 \\
22 & 486 & \(2 \cdot 3^{5}\) & 1 & 42 & 134643 & \(3 \cdot 37 \cdot 1213\) & 1 \\
23 & 644 & \(2^{2} \cdot 7 \cdot 23\) & 1 & 43 & 178364 & \(2^{2} \cdot 17 \cdot 43 \cdot 61\) & 1 \\
\hline
\end{tabular}
\caption{The terms \(R_n\), \(4 \le n \le 43\), and their  factorization.}
\label{tab:perrin_petits}
\end{table}
The gcd of the exponents  is \(1\) for every \(n\) with \(4 \le n \le 43\): no \(R_n\) is a perfect power \(y^k\) with \(y \ge 2\) and \(k \ge 2\). Hence there is no solution of \(R_n = y^k\) for \(2 \le y \le 10^4\).
\section{The Padovan sequence}\label{sec:padovan}
Throughout this section, we assume \(y \ge 2\), \(k \ge 2\) and \(P_n = y^k\).
Since \(P_0,\dots,P_5 = 1,1,1,2,2,3\) are all strictly less than \(4\), we have \(n \ge 6\).

\subsection{A bound obtained using Matveev's theorem}

\begin{proposition}\label{prop:borne_padovan}
If \(P_n = y^k\) with \(n \ge 6\), \(y \ge 2\), \(k \ge 2\), then \(k < n\) and
\begin{equation}\label{eq:borne_padovan}
\frac{3}{2}\, n \log\alpha \;<\; 7.154\cdot 10^{12}\,(\log y)(1+\log n).
\end{equation}
\end{proposition}

\begin{proof}
The inequality \(k<n\) follows from Lemma~\ref{lem:croissance}. Set
\(\Lambda_P = y^k (a\alpha^n)^{-1} - 1\). By Lemma~\ref{lem:erreur_binet},
\[
|\Lambda_P| = \frac{|P_n - a\alpha^n|}{a\alpha^n} \le \frac{1}{2a}\,\alpha^{-3n/2} < \alpha^{-3n/2},
\]
because \(a > 1/2\) and hence \(1/(2a) < 1\). Moreover, \(\Lambda_P \ne 0\)
by Lemma~\ref{lem:non_nul}. We apply Theorem~\ref{thm:matveev} with
\(t=3\), \(D=3\), \(\gamma_1=y\), \(\gamma_2=\alpha\), \(\gamma_3=a\), \(b_1=k\), \(b_2=-n\),
\(b_3=-1\) and \(B=n\) (since \(k<n\)). We have
\[
A_1 = 3\log y,\qquad A_2 = \log\alpha \le 0.2812,\qquad A_3 = \log 23 \le 3.1355 ,
\]
because \(3\,\mathrm{h}(a) = \log 23\). The Matveev constant is
\[
1.4\cdot 30^{6}\cdot 3^{4.5}\cdot 3^{2}(1+\log 3)\cdot 3\log\alpha\cdot\log 23
\;<\; 7.154 \cdot 10^{12}.
\]
We obtain \(\log|\Lambda_P| > -7.154\cdot 10^{12}(\log y)(1+\log n)\). Combining this with
\(\log|\Lambda_P| < -\tfrac32 n\log\alpha\), we then obtain \eqref{eq:borne_padovan}.
\end{proof}

\textbf{Global upper bound for \(y\le 10^4\).} We have \(\log y \le \log 10^4 < 9.2104\), therefore
\(7.154\cdot 10^{12}\log y < 6.59\cdot 10^{13}\), and \eqref{eq:borne_padovan} gives, for all bases \(2\le y\le 10^4\),
\[
\tfrac32\, n\log\alpha < 6.59\cdot 10^{13}\,(1+\log n).
\]
Dividing by \(\tfrac32\log\alpha > 0.4217\), we obtain \(n < 1.563\cdot 10^{14}(1+\log n)\).
For \(n\ge 3\), we have \(1+\log n \le 2\log n\), hence
\[
\frac{n}{\log n} < 3.13\cdot 10^{14} =: T .
\]
Lemma~\ref{lem:analytique} with \(m=1\) gives \(n < 2T\log T\), and since \(\log T \le 33.38\),
\[
n < 2\cdot 3.13\cdot 10^{14}\cdot 33.38 < 2.10\cdot 10^{16} =: N_0 .
\]
\subsection{Reduction of the bound (inhomogeneous case)}

Unlike in the Perrin case, the presence of the coefficient \(a\) in \(\Lambda_P\) makes the linear form \emph{inhomogeneous}: we cannot use Lemma \ref{lem:meilleure_approx}, so we use Lemma \ref{lem:dujella}. 

\begin{proposition}\label{prop:reduc_padovan}
Let \(P_n=y^k\) with \(n\ge 6\), \(2\le y\le 10^4\), \(k\ge 2\), and set
\[
\tau = \frac{\log\alpha}{\log y},\qquad \mu = \frac{\log a}{\log y}\ (<0).
\]
Then \(\tau\) is irrational and
\begin{equation}\label{eq:padovan_approx}
|n\tau - k + \mu| < \frac{2}{\log y}\,\alpha^{-3n/2}.
\end{equation}
If \(M\ge n\) is a real number, \(p/q\) a convergent of \(\tau\) with \(q=q_K\), \(K\ge1\), and
\(\varepsilon = \|\mu q\| - M\|\tau q\| > 0\), then
\begin{equation}\label{eq:padovan_red}
n < \frac{2}{3\log\alpha}\,\log\frac{2q}{\varepsilon\,\log y}.
\end{equation}
\end{proposition}

\begin{proof}
If \(\tau = r/s\) with \(r,s \ge 1\), then \(\alpha^s = y^r \in \mathbb{Q}\), which contradicts Lemma \ref{lem:non_nul}; thus \(\tau\) is irrational. Recall that \(\Lambda_P = y^k(a\alpha^n)^{-1} - 1\). We have \(|\Lambda_P| < \alpha^{-3n/2} \le \alpha^{-9} < \frac{1}{2}\), therefore \(|\log(1 + \Lambda_P)| \le 2|\Lambda_P|\), and since \(\log(1 + \Lambda_P) = k\log y - n\log\alpha - \log a\),
\[
|k\log y - n\log\alpha - \log a| < 2\alpha^{-3n/2}.
\]
Now \(k\log y - n\log\alpha - \log a = -(n\tau - k + \mu)\log y\); dividing by \(\log y\) we obtain \eqref{eq:padovan_approx}. If \(\varepsilon > 0\), Lemma \ref{lem:dujella} with \(\delta = \frac{2}{\log y}\alpha^{-3n/2}\) gives \(\frac{2}{\log y}\alpha^{-3n/2} > \frac{\varepsilon}{q}\), that is \(\alpha^{3n/2} < \frac{2q}{\varepsilon \log y}\); taking logarithms and dividing by \(\frac{3}{2}\log\alpha\), we obtain \eqref{eq:padovan_red}.
\end{proof}

\begin{remark}
We choose \(q>6M\) because \(M\|\tau q\| < M/q_{K+1} < 1/6\), so that \(\varepsilon>0\) as soon as
\(\mu q\) is at a distance \(>1/6\) from the nearest integers; if \(\varepsilon\le0\), we use the next convergent.
\end{remark}

\textbf{Iteration.} Let us fix \(y\). We set \(M_0=N_0=2{.}10\cdot10^{16}\) (so \(n\le M_0\)). For \(j\ge0\),
let \(K_j\) be the smallest index \(K\ge1\) such that \(q_K>6M_j\) \emph{and} \(\varepsilon_j = \|\mu q_K\|-M_j\|\tau q_K\|>0\)
(scanning the convergents starting from the first one with \(q_K>6M_j\)), and
\[
M_{j+1} = \frac{2}{3\log\alpha}\,\log\frac{2q_{K_j}}{\varepsilon_j\log y}.
\]
Then \(n<M_{j+1}\). We stop as soon as  \(\lfloor M_{j+1}\rfloor\ge\lfloor M_j\rfloor\).

\textbf{Example:} \(y=2\). Here \(\tau=[0;2,2,6,1,1,1,2,1,13,\dots]\) and \(\mu=-0{.}46968\ldots\)

\begin{center}
\begin{tabular}{rrrrl}
\hline
step  & \(K\) & \(q_K\) & \(\varepsilon\) & new bound \\
\hline
1 & 42 & 1\,814\,208\,205\,674\,503\,586 & 0.2621 & \(n<105{.}36\) \\
2 & 9  & 5312 & 0.05093 & \(n<29{.}91\) \\
3 & 8  & 387  & 0.2281  & \(n<20{.}14\) \\
4 & 8  & 387  & 0.2299  & \(n<20{.}12\) \\
\hline
\end{tabular}
\end{center}

Therefore \(n \le 20\). Note that at step 3, although \(q_7=281 > 6M\), the condition \(\varepsilon > 0\) fails for this value, so the algorithm selects the next convergent \(K=8\) (\(q_8=387\)).

\textbf{All bases \(2 \le y \le 10^4\).} The same computation, carried out by computer for each \(y\) (Appendix \ref{app:code}, Listing 2) gives a final bound \(M_{\mathrm{final}}(y) < 45.71\), the maximum \(45.704\) being attained for \(y = 3480\). Thus every solution satisfies \(n \le 45\).
\subsection{Verification of the terms \(P_n\), \(6 \le n \le 45\)}

As already explained in Section \ref{sec:perrin}, Table 2 gives the terms \(P_n\), \(6 \le n \le 45\), and their gcd.

\begin{table}[htbp]
\centering
\footnotesize
\renewcommand{\arraystretch}{1.1}
\begin{tabular}{rrlc|rrlc}
\hline
\(n\) & \(P_n\) & factorization & gcd & \(n\) & \(P_n\) & factorization  & gcd \\
\hline
6 & 4 & \(2^{2}\) & 2 & 26 & 1081 & \(23 \cdot 47\) & 1 \\
7 & 5 & \(5\) & 1 & 27 & 1432 & \(2^{3} \cdot 179\) & 1 \\
8 & 7 & \(7\) & 1 & 28 & 1897 & \(7 \cdot 271\) & 1 \\
9 & 9 & \(3^{2}\) & 2 & 29 & 2513 & \(7 \cdot 359\) & 1 \\
10 & 12 & \(2^{2} \cdot 3\) & 1 & 30 & 3329 & \(3329\) & 1 \\
11 & 16 & \(2^{4}\) & 4 & 31 & 4410 & \(2 \cdot 3^{2} \cdot 5 \cdot 7^{2}\) & 1 \\
12 & 21 & \(3 \cdot 7\) & 1 & 32 & 5842 & \(2 \cdot 23 \cdot 127\) & 1 \\
13 & 28 & \(2^{2} \cdot 7\) & 1 & 33 & 7739 & \(71 \cdot 109\) & 1 \\
14 & 37 & \(37\) & 1 & 34 & 10252 & \(2^{2} \cdot 11 \cdot 233\) & 1 \\
15 & 49 & \(7^{2}\) & 2 & 35 & 13581 & \(3^{3} \cdot 503\) & 1 \\
16 & 65 & \(5 \cdot 13\) & 1 & 36 & 17991 & \(3^{2} \cdot 1999\) & 1 \\
17 & 86 & \(2 \cdot 43\) & 1 & 37 & 23833 & \(23833\) & 1 \\
18 & 114 & \(2 \cdot 3 \cdot 19\) & 1 & 38 & 31572 & \(2^{2} \cdot 3^{2} \cdot 877\) & 1 \\
19 & 151 & \(151\) & 1 & 39 & 41824 & \(2^{5} \cdot 1307\) & 1 \\
20 & 200 & \(2^{3} \cdot 5^{2}\) & 1 & 40 & 55405 & \(5 \cdot 7 \cdot 1583\) & 1 \\
21 & 265 & \(5 \cdot 53\) & 1 & 41 & 73396 & \(2^{2} \cdot 59 \cdot 311\) & 1 \\
22 & 351 & \(3^{3} \cdot 13\) & 1 & 42 & 97229 & \(11 \cdot 8839\) & 1 \\
23 & 465 & \(3 \cdot 5 \cdot 31\) & 1 & 43 & 128801 & \(19 \cdot 6779\) & 1 \\
24 & 616 & \(2^{3} \cdot 7 \cdot 11\) & 1 & 44 & 170625 & \(3 \cdot 5^{4} \cdot 7 \cdot 13\) & 1 \\
25 & 816 & \(2^{4} \cdot 3 \cdot 17\) & 1 & 45 & 226030 & \(2 \cdot 5 \cdot 7 \cdot 3229\) & 1 \\
\hline
\end{tabular}
\caption{The terms \(P_n\), \(6\le n\le45\), and their factorization.}
\label{tab:padovan_petits}
\end{table}

\vspace{7.5cm}
The gcd of the exponents is at least 2 exactly for \(n = 6, 9, 11\) and \(15\), with the following factorizations:
\[
P_6 = 2^2, \quad P_9 = 3^2, \quad P_{11} = 2^4 = 4^2, \quad P_{15} = 7^2.
\]
Consequently, for all bases \(2 \le y \le 10^4\) and all exponents \(k \ge 2\), the solutions \((n, y, k)\) of \(P_n = y^k\) are exactly:
\[
(6, 2, 2), \quad (9, 3, 2), \quad (11, 2, 4), \quad (11, 4, 2) \quad \text{and} \quad (15, 7, 2).
\]

This completes the proof of Theorem \ref{theormePrincipal}.

\begin{remark}
The bound obtained from Matveev's theorem depends on \(\log y\), and the reduction is performed base by base. This is exactly why our main theorem is restricted to bases \(2 \le y \le 10^4\).
\end{remark}

\begin{conjecture}
For all integers \(y \ge 2\) and \(k \ge 2\), the equation \(R_n = y^k\) has no solutions, and the equation \(P_n = y^k\) has only the five solutions given in Theorem \ref{theormePrincipal}.
\end{conjecture}

\appendix
\section{APPENDIX}\label{app:code}
The computations were carried out with SageMath, version~10.9, using real arithmetic with a precision of \(512\) bits . Listing~\ref{lst:perrin}
handles the Perrin sequence (Section~\ref{sec:perrin}), with the initial bound \(N_0 = 2{.}90\cdot10^{13}\).
Listing~\ref{lst:padovan} handles the Padovan sequence (Section~\ref{sec:padovan}), with the initial bound \(N_0 = 2{.}10\cdot10^{16}\).

\begin{lstlisting}[language=Python, caption={Continued fraction reduction for the Perrin sequence.}, label={lst:perrin}]
from sage.all import *

# High-precision constants (512 bits, approximately 154 digits)
R = RealField(512)
alpha = R(((9 - sqrt(R(69))) / 18)**(R(1)/3)
          + ((9 + sqrt(R(69))) / 18)**(R(1)/3))
ln_alpha = log(alpha)

# Initial bound (analytical lemma)
N_0 = R('2.90e13')

def first_q(tau, M):
    """First denominator q_K of a convergent (K >= 1) such that q_K > M"""
    x = tau
    q2, q1 = ZZ(1), ZZ(0)          # q_{-2}, q_{-1}
    j = 0
    while True:
        a = ZZ(floor(x))
        q = a * q1 + q2
        if j >= 1 and R(q) > M:
            return j, q
        x = 1 / (x - a)
        q2, q1 = q1, q
        j += 1

def reduire_borne_perrin(y):
    tau = ln_alpha / log(R(y))
    M = N_0
    etapes = []
    while True:
        K, q = first_q(tau, M)
        M_new = R(2) / (3 * ln_alpha) * log(R(8) * R(q) / log(R(y)))
        if M_new >= M:
            break
        etapes.append((K, q, M_new))
        M = M_new
    return M, etapes

max_borne, y_max = R(0), None
for y in range(2, 10001):
    M_final, etapes = reduire_borne_perrin(y)
    if M_final > max_borne:
        max_borne, y_max = M_final, y

print("Maximum bound :", max_borne.n(digits=15), "at =", y_max)
print("Final integer bound: n <=", ceil(max_borne) - 1)
\end{lstlisting}

\noindent \textbf{Output:}
\begin{verbatim}
Computation of the reduce bound for  2 <= y <= 10000
Conclusion : For all bases in 2 <= y <= 10000, n <= 43.
\end{verbatim}
\begin{lstlisting}[language=Python, caption={Continued fraction reduction for the Padovan sequence (inhomogeneous case).}, label={lst:padovan}]
from sage.all import *

#High-precision constants (512 bits, approximately 154 digits)
R = RealField(512)
alpha = R(((9 - sqrt(R(69))) / 18)**(R(1)/3)
          + ((9 + sqrt(R(69))) / 18)**(R(1)/3))
ln_alpha = log(alpha)
a = (alpha**2 + alpha) / (3*alpha**2 - 1)   # Padovan Binet coefficient
ln_a = log(a)

#Initial bound (analytical lemma)
N_0 = R('2.10e16')

def dist(x):
    """Distance from x to the nearest integer"""
    return abs(x - R(ZZ(x.round())))

def denominateurs(tau, qmax):
    """Denominators q_0, q_1, ... of the convergents of tau, up to the first q_j > qmax"""
    x = tau
    q2, q1 = ZZ(1), ZZ(0)
    qs = []
    while True:
        c = ZZ(floor(x))
        q = c*q1 + q2
        qs.append(q)
        if R(q) > qmax:
            return qs
        x = 1/(x - c)
        q2, q1 = q1, q

def reduire_borne_padovan(y):
    ln_y = log(R(y))
    tau = ln_alpha / ln_y
    mu = ln_a / ln_y                    # mu = log(a)/log(y)  < 0 
    qs = denominateurs(tau, R(10)**45)
    M = N_0
    etapes = []
    while True:
        K0 = next(j for j in range(1, len(qs)) if R(qs[j]) > 6*M)
        choix = None
        for K in range(K0, K0 + 8):
            q = qs[K]
            eps = dist(mu*q) - M*dist(tau*q)
            if eps > 0:
                choix = (K, q, eps)
                break
        if choix is None:
            raise ValueError(f"No convergent with epsilon > 0 for y = {y}")
        K, q, eps = choix
        M_new = R(2)/(3*ln_alpha) * log(2*R(q)/(eps*ln_y))
        if M_new >= M:
            break
        etapes.append((K, q, eps, M_new))
        stable = (floor(M_new) >= floor(M))
        M = M_new
        if stable:
            break
    return M, etapes

# For all bases 2 <= y <= 10000
max_borne, y_max = R(0), None
min_et, max_et = 10**9, 0
for y in range(2, 10001):
    M_final, etapes = reduire_borne_padovan(y)
    min_et, max_et = min(min_et, len(etapes)), max(max_et, len(etapes))
    if M_final > max_borne:
        max_borne, y_max = M_final, y

print("Maximum bound:", max_borne.n(digits=15), "at y =", y_max)
print("Final integer bound: n <=", ceil(max_borne) - 1)
print("Number of iterations: between", min_et, "and", max_et)
\end{lstlisting}

\end{document}